\documentclass[11pt]{article}
\usepackage[T1]{fontenc}
\usepackage[utf8]{inputenc}
\usepackage{lmodern}
\usepackage[margin=1in]{geometry}
\usepackage{amsmath,amssymb,amsthm,mathtools}
\usepackage{booktabs,enumitem,microtype}
\usepackage[backend=biber,style=alphabetic,sorting=nyt,maxbibnames=99,
  doi=true,url=false,isbn=false]{biblatex}
\usepackage{xcolor}
\usepackage[colorlinks=true,linkcolor=blue!55!black,citecolor=blue!55!black,
  urlcolor=blue!55!black]{hyperref}
\hypersetup{pdftitle={Quadratic SOS multipliers in Hilbert 17th Problem}}
\newtheorem{theorem}{Theorem}[section]
\newtheorem{proposition}[theorem]{Proposition}
\newtheorem{lemma}[theorem]{Lemma}

\theoremstyle{definition}

\theoremstyle{remark}
\newtheorem{remark}[theorem]{Remark}
\numberwithin{equation}{section}
\newcommand{\R}{\mathbb R}
\newcommand{\C}{\mathbb C}
\newcommand{\PP}{\mathbb P}
\newcommand{\sos}{\Sigma}
\newcommand{\tr}{\operatorname{tr}}
\newcommand{\rank}{\operatorname{rank}}
\newcommand{\cone}{\operatorname{cone}}
\newcommand{\Sym}{\operatorname{Sym}}
\newcommand{\interior}{\operatorname{int}}
\newcommand{\ev}{\operatorname{ev}}
\newcommand{\calO}{\mathcal O}
\newcommand{\calI}{\mathcal I}
\newcommand{\Span}{\operatorname{span}}

\setlist[enumerate]{label=\textup{(\roman*)},leftmargin=2em}
\allowdisplaybreaks[2]

\title{The cases of Hilbert 17th Problem where 
a quadratic multiplier suffices}
\author{Nicholas Coleman\thanks{SelfAdjoint LLC, \url{ncole.gresearch@gmail.com}}
\and
Dmitrii V. Pasechnik\thanks{Northwestern University, \url{dima@pasechnik.info}}
\footnote{Corresponding author.}}
\date{2026-12-11}

\begin{document}
\maketitle

\begin{abstract}
Let $P_{n,2d}$ be the cone of nonnegative $n$-ary forms of degree $2d$.  Every
$F\in P_{3,6}\cup P_{4,4}$ admits a nonzero quadratic sum-of-squares
multiplier. We give a common proof through determinant maximization: a strictly
positive form outside the sum-of-squares cone is the sum of an interior sum of
squares and an exposed extreme nonnegative form with ten real projective zeros.
For quartics, the multiplier follows from the conjugate-cubic factorization of
the branch sextic of a quartic symmetroid. For sextics, it follows from the
normalization conic and the conductor at the ten nodes.  Trace normalization
extends the result to the boundary. The multiplier can have rank at most three
in the quartic case and rank two in the non-SOS sextic case. For a non-SOS
extreme quartic, the leading quadratic at every real zero is itself a
multiplier; counterexamples by the 1st author show that this prescribed choice
can fail for general boundary quartics.  We also give an obstruction in five
variables and degree four.  Combined with the ternary-octic obstruction of
Blekherman--Smith--Velasco and the quaternary-sextic obstruction of
Guo--Kaltofen--Zhi, it shows that the two cases $(n,2d)=(3,6)$ or $(4,4)$ are
exactly the non-Hilbert cases in which quadratic SOS multipliers suffice for
every nonnegative form.
\end{abstract}

\section{Statements and notation}

Let $H_{n,m}=\R[x_1,\ldots,x_n]_m$ be the vector space of homogeneous
polynomials, also called
forms, of degree $m$. We use the cones
\begin{equation}\label{eq:conesP}
 P_{n,2d}=\{F\in H_{n,2d}:F(x)\geq0\text{ for all }x\in\R^n\}
\supseteq
 \sos_{n,2d}=\left\{\sum_j h_j^2:h_j\in H_{n,d}\right\}.
\end{equation}
The notation $F>0$ means positivity away from the origin. A quadratic
SOS multiplier for $F$ is a form $0\ne q\in\sos_{n,2}=P_{n,2}$ such that
$qF\in\sos_{n,2d+2}$.

Hilbert's 17th Problem (solved in full generality by Artin and Schreier, and by Hilbert
himself for the case $n=3$) asks for a decomposition of $F\in P_{n,2d}$ as
a sum of squares of rational functions. Equivalently, it asks for existence of
$q\in \sos_{n,2d'}$ so that $qF\in\sos_{n,2d+2d'}$. For $n>3$, there are no tight
bounds known on $d'$.
In this paper we fully settle the case of $q$ of degree $2$, i.e. $d'=1$.

\newpage
\begin{theorem}[Quadratic SOS multipliers]
\label{thm:classification}
For positive integers $n,d$, the following are equivalent:
\begin{enumerate}
\item Every $F\in P_{n,2d}$ has a nonzero quadratic SOS multiplier.
\item Every strictly positive $F\in P_{n,2d}$ has a nonzero quadratic
SOS multiplier.
\item One has
\begin{equation}\label{eq:classification}
 n\leq2,\qquad\text{or}\ d=1,\qquad\text{or}\qquad
 (n,2d)\in\{(3,4),(3,6),(4,4)\}.
\end{equation}
\end{enumerate}
In the cases $n\leq2$, $d=1$, and $(n,2d)=(3,4)$, every nonnegative
form is already SOS.
Among the remaining cases, $(3,6)$ and $(4,4)$
are exactly those for which an SOS multiplier might be needed, and a 
quadratic SOS multiplier always suffices.
\end{theorem}

The last assertion concerns the degree of the multiplier, not the degree
of a common denominator in a rational-function representation. It also
allows the multiplier to depend on $F$. It makes no assertion that one
fixed quadratic works throughout either cone (in fact, such an assertion is known to be false).
The five-variable obstruction gives a lower bound on the multiplier degree;
it does not assert sufficiency of quartic multipliers there.

For $(n,2d)=(3,4)$ one has equality of cones in \eqref{eq:conesP},
by the famous \cite{Hilbert1888}.
By [loc.cit.], the containment in \eqref{eq:conesP} is strict for $(n,2d)=(3,2d)$
and $d>2$, and for $(n,2d)$ with $n>3$, $d>1$.
Note that $\sos_{n,2}=P_{n,2}$.
For a nonnegative $q(x)=x^TAx$, its rank is the rank of the symmetric positive
semidefinite matrix $A$.

The positive direction of the theorem has the following more precise
form. For a projective set $Z\subset\PP^{n-1}(\R)$, put
\[
 I_m(Z)=\{h\in H_{n,m}:h(p)=0\text{ for every }p\in Z\},
 \qquad
 P_Z=\{h\in P_{n,2d}:h|_Z=0\}.
\]
Vanishing is independent of the nonzero representatives chosen for the
projective points. We write $Z(F)$ for the real projective zero set of $F$.

\begin{theorem}[Exposed remainder and multiplier construction]
\label{thm:positive}
Let $(n,2d)=(4,4)$ or $(3,6)$.
\begin{enumerate}
\item If $F>0$ and $F\notin\sos_{n,2d}$, then
\begin{equation}\label{eq:decomposition}
 F=g+s,\qquad s\in\interior\sos_{n,2d},
\end{equation}
where $g$ spans an exposed extreme ray of $P_{n,2d}$ and
\begin{equation}\label{eq:ten-contacts}
 |Z(g)|=10,\qquad I_d(Z(g))=0.
\end{equation}
\item If $g$ spans a non-SOS exposed extreme ray, then for every
$p\in Z(g)$ there is a quadratic $q\geq0$ of rank $n-1$, whose
kernel is the line representing $p$, such that
\begin{equation}\label{eq:three-squares}
 qg=h_1^2+h_2^2+h_3^2,
 \qquad h_i\in H_{n,d+1}.
\end{equation}
\item Every $F\in P_{n,2d}$ has a nonzero quadratic SOS multiplier
of rank at most $n-1$. If $F\notin\sos_{n,2d}$, this multiplier
has rank two for $(n,2d)=(3,6)$, and rank two or three for $(4,4)$.
\end{enumerate}
\end{theorem}

Hilbert's SOS classification is the source of the exceptional cases
in the first sentence following \eqref{eq:classification}
\cite{Hilbert1888}. The sextic multiplier theorem is classical
\cite[\S8, p.~196]{Hilbert1893}; we give a common proof of the two
positive cases and to retain the geometry of the multiplier.

An earlier unified geometric study of these two cases is
\textcite{Blekherman2012}: Theorems~1.1--1.2 describe separation
from SOS by Cayley--Bacharach relations, Theorems~1.6--1.7 classify
the possible ranks of extreme rays of $\sos_{n,2d}^*$, and
Corollaries~1.3--1.4 give minimum SOS lengths three and four,
respectively, for strictly positive forms on $\partial\sos_{3,6}$
and $\partial\sos_{4,4}$. Its proof of Theorem~2.7 uses
$n(d-1)=2d$, whose only solutions with $n\geq3$, $d\geq2$ are
these two cases. This is a geometric predecessor of the present
multiplier question. The subsequent algebraic-boundary analysis is
\cite[Theorem~1]{BHORS2012}.

The determinant-maximization construction and its contact condition
are already present in \textcite[Theorem~2.2]{IllmerNetzer2026}.
The quartic geometric input is the branch-curve factorization in
\textcite[proof of Theorem~3, pp.~1727--1728]{BHORS2012}. For comparison, the
earlier general quartic bound in \textcite[Theorem~2]{Pasechnik2026}
uses a product of two quadratic SOS multipliers.
Pasechnik also conjectured that the leading quadratic at a chosen real
zero is itself a multiplier. Coleman found the first counterexample
to this stronger assertion \cite{Coleman2026}. On the other hand,
Section~\ref{sec:prescribed} proves it for every extreme quartic and
every chosen zero, and explains its failure for general boundary forms.

The proof below supplies the passage from ten independent contacts to
an exposed ray, including the possibility of degenerate quartic zeros.
For the negative direction of Theorem~\ref{thm:classification}, the
essential parameter pairs are $(3,8)$, $(4,6)$, and $(5,4)$.
The obstruction for $(4,6)$ is the published result of
\textcite[Example~5.3, item~1, p.~201]{GKZ2012}.
Section~\ref{sec:obstructions} treats each pair and then explains
propagation to larger degrees and more variables. In particular, it
distinguishes the obstruction in $P_{5,4}$ from the stronger question
whether degree-four SOS multipliers suffice for all of $P_{5,4}$.

\paragraph{History and novelty of the proof, future directions.}
In 2015 the 2nd author showed that a quartic multiplier sufficed for the case
$(n,2d)=(4,4)$. By reducing any $f\in P_{4,4}$ to $f=a_2 u^2+2 a_3 u+a_4$ (i.e. to the
case of a real zero), with $a_k\in P_{3,k}$,
observing that $a_2 f=(a_2u+a_3)^2+a_2 a_4-a_3^2$, and using \cite{Hilbert1893}
to observe that there exists $q\in\sos_{3,2}$ so that $q(a_2 a_4-a_3^2)\in\sos_{3,8}$,
he concluded that $qa_2 f\in\sos_{4,8}$.\\ The reduction of 
Proposition~\ref{prop:optimization} is better, and best possible in the sense of how many real zeros
$f$ gets. In was discovered in December 2026 by the 2nd author, while trying to work through
details of AI-generated \cite{Coleman2026} by the 1st author. We are preparing a revision of [loc.cit.],
which, apart from showing existence of a degree 2 and rank 2 quadratic multiplier $q$ for $f\in P_{4,4}$,
also shows a tight lower bound, $5$, on the number of summands in SOS decomposition of $qf$.\\
Computations validating various claims in the text
can be carried out using tests in \href{https://github.com/dimpase/quadmult}{GitHub repository}.

\section{Closedness, exposed faces, and normalization}
\label{sec:preliminaries}

Put $\rho(x)=x_1^2+\cdots+x_n^2$, and let
\[
 L(F)=\int_{S^{n-1}}F\,d\sigma
\]
for the rotation-invariant probability measure $\sigma$. Choose a basis
$v_m=(v_1,\ldots,v_N)^T$ of $H_{n,m}$ orthonormal for
$\langle h,k\rangle=L(hk)$. Its Gram map is
\[
 \Gamma_m:\Sym_N(\R)\longrightarrow H_{n,2m},
 \qquad \Gamma_m(Q)=v_m^TQv_m.
\]
It is surjective, since each monomial of degree $2m$ is a product of
two degree-$m$ monomials, and
\begin{equation}\label{eq:trace-gram}
 L(\Gamma_m(Q))=\tr Q.
\end{equation}
For the Gram-matrix characterization of sums of squares and closedness
of the fixed-degree SOS cone, see
\textcite[\S3.3, Lemma~3.8, and \S3.8, Corollary~3.34]{Laurent2009}.
The dual description
$\ell\in\sos_{n,2m}^*\iff[\ell(v_i v_j)]_{i,j}\succeq0$
is recalled in \textcite[Lemma~2.1]{Blekherman2012}.
We include the trace proof, since the same normalization also gives
closedness of the quadratic-multiplier condition.

\begin{lemma}\label{lem:sos-closed}
The cone $\sos_{n,2m}$ is closed. The set
\[
 \mathcal M_{n,2d}^{(2)}
 =\{F\in H_{n,2d}:qF\in\sos_{n,2d+2}
       \text{ for some }0\ne q\in\sos_{n,2}\}
\]
is also closed. The latter assertion remains true if the rank of $q$
is required to be at most a fixed integer.
\end{lemma}

\begin{proof}
If $F_j=\Gamma_m(Q_j)\to F$ with $Q_j\succeq0$, then
\eqref{eq:trace-gram} bounds $\tr Q_j$. A subsequence of the Gram
matrices converges to a positive semidefinite Gram matrix for $F$.

For the second assertion write $q_j=x^TA_jx$ and rescale each identity
so that $\tr A_j=1$. The set
\[
 \{A\succeq0:\tr A=1\}
\]
is compact. After passing to a subsequence, $A_j\to A\succeq0$
with $\tr A=1$. Thus $q=x^TAx$ is nonzero, and
$q_jF_j\to qF$. Closedness of the fixed-degree SOS cone implies
$qF\in\sos_{n,2d+2}$. Rank at most a fixed integer is a closed
matrix condition, so the same argument preserves a rank upper bound.
\end{proof}

\begin{lemma}[Rank-one cancellation]\label{lem:rank-one}
If $F\in H_{n,2d}$ has a rank-one quadratic SOS multiplier, then
$F\in\sos_{n,2d}$.
\end{lemma}

\begin{proof}
Absorb a positive scalar and write the identity as
$\ell^2F=\sum_j h_j^2$ for a nonzero real linear form $\ell$.
On the real hyperplane $\ell=0$, every $h_j$ vanishes. Hence $\ell$
divides every $h_j$, and cancellation gives an SOS expression for $F$.
\end{proof}

We will also use the relationship between exposed faces and zeros.
The dual cone $P_{n,2d}^*$ is generated by evaluations on the unit
sphere; see also \cite[\S1.1, p.~618]{Blekherman2012}.
Indeed, their conical hull is closed: each generator takes the
value $1$ on $\rho^d$, which bounds the total coefficient mass in a
convergent conical combination. Its dual is exactly $P_{n,2d}$, so
the assertion follows from the bipolar theorem
\cite[Theorem~14.1]{Rockafellar1970}.

\begin{lemma}\label{lem:exposed-ideal}
If $g\in P_{n,2d}\setminus\sos_{n,2d}$ spans an exposed extreme
ray, then $I_d(Z(g))=0$.
Conversely, if $Z$ is finite and $P_Z$ is a ray, then this ray is
exposed by the sum of the evaluations at $Z$.
\end{lemma}

\begin{proof}
An exposing functional is a finite positive combination of point
evaluations. Its supporting points must be zeros of $g$. If a nonzero
$h\in H_{n,d}$ vanished on all of $Z(g)$, the same functional would
vanish on $h^2$, placing $h^2$ in the exposed ray. This would make
$g$ SOS, a contradiction. The converse follows because a sum of
nonnegative evaluations is zero exactly when every summand is zero.
\end{proof}

\section{The determinant-maximization argument}
\label{sec:optimization}

The following construction applies to all numbers of variables and
all even degrees. Its conclusion alone need not imply extremality.

\begin{proposition}[A nonnegative remainder with independent contacts]
\label{prop:optimization}
Let $F>0$ be a form in $H_{n,2d}$. Put $N=\dim H_{n,d}$ and use
the orthonormal basis $v=v_d$ above. The problem
\begin{equation}\label{eq:maxdet}
 \begin{aligned}
 &\text{maximize} &&\log\det Q,\\
 &\text{subject to}&& Q\succ0,\qquad F-\Gamma_d(Q)\in P_{n,2d}
 \end{aligned}
\end{equation}
has a unique solution $Q_*$. If $s=\Gamma_d(Q_*)$ and $g=F-s$,
then $s\in\interior\sos_{n,2d}$ and $I_d(Z(g))=0$.
If $F$ is not SOS, neither is $g$.
\end{proposition}

\begin{proof}
The feasible set with $Q\succeq0$ is closed and bounded, since
\[
 \tr Q=L(\Gamma_d(Q))\leq L(F).
\]
It contains $\varepsilon I\succ0$ for sufficiently small
$\varepsilon>0$, by compactness of the sphere and strict positivity
of $F$. Maximizing the continuous function $\det Q$ on this compact
set therefore gives a positive definite maximizer. Strict concavity
of $\log\det$ gives uniqueness
\cite[\S3.1.5]{BoydVandenberghe2004}. Since the Gram map is surjective,
the image of the positive definite cone is open in $H_{n,2d}$;
therefore $s$ is an interior SOS.

Let $Z$ temporarily denote the zero set of $g$ on the sphere. If $Z$
were empty, a small positive multiple of $I$ could be added to
$Q_*$, increasing the objective while maintaining feasibility.
Thus $Z\ne\varnothing$. Consider the contact cone
\[
 K=\cone\{v(p)v(p)^T:p\in Z\}.
\]
The generating set is compact and its traces $\|v(p)\|^2$ are
bounded away from zero. These trace bounds show that $K$ is closed.
We claim that
\begin{equation}\label{eq:contact}
 Q_*^{-1}=\sum_{i=1}^r\lambda_i v(p_i)v(p_i)^T,
 \qquad p_i\in Z,\quad\lambda_i>0.
\end{equation}
Conical Carath\'eodory permits $r\leq N(N+1)/2$
\cite[Corollary~17.1.2]{Rockafellar1970}.

If $Q_*^{-1}\notin K$, separation supplies a symmetric matrix $D$
such that
\[
 \tr(Q_*^{-1}D)>0,
 \qquad v(p)^TDv(p)\leq0\quad(p\in Z).
\]
Replace $D$ by $D-\delta I$, with $\delta>0$ sufficiently small.
The first inequality remains strict, and the second becomes uniformly
strict on $Z$. It therefore holds on a neighborhood of $Z$.
On the complement, $g$ has a positive minimum. For all sufficiently
small $t>0$, the matrix $Q_*+tD$ is consequently positive definite
and feasible. But
\[
 \left.\frac{d}{dt}\log\det(Q_*+tD)\right|_{t=0}
   =\tr(Q_*^{-1}D)>0,
\]
contradicting optimality. This proves \eqref{eq:contact}.

If $h=\alpha^Tv$ vanishes on $Z(g)$, then
\[
 \alpha^TQ_*^{-1}\alpha
    =\sum_i\lambda_i h(p_i)^2=0.
\]
Positive definiteness forces $\alpha=0$, proving $I_d(Z(g))=0$.
Finally, $g$ being SOS would make $F=g+s$ SOS.
\end{proof}

This is the contact argument of
\textcite[Theorem~2.2]{IllmerNetzer2026}, included to specify the
exact optimization problem and its consequences. In particular,
\eqref{eq:maxdet} is a convex optimization problem with an exact
nonnegativity-cone constraint, or equivalently infinitely many linear
inequalities on $Q$. It is not, as written, a finite semidefinite
program. The multiplier search in Section~\ref{sec:sdp} is an SDP.

\begin{remark}[Ellipsoids, optimal design, and Gram analytic centers]
The optimization has a classical geometric interpretation. Put
\[
 w(p)=\frac{v(p)}{\sqrt{F(p)}},\qquad
 \mathcal K_F=\{\pm w(p):p\in S^{n-1}\}.
\]
Feasibility means that the centered ellipsoid
$E_Q=\{z\in\R^N:z^TQz\leq1\}$ contains $\mathcal K_F$.
Since its volume is proportional to $(\det Q)^{-1/2}$,
\eqref{eq:maxdet} finds the minimum-volume enclosing, or L\"owner,
ellipsoid. The set $\mathcal K_F$ spans $\R^N$ and is centrally
symmetric, so its minimum-volume enclosing ellipsoid is centered
at the origin. The underlying ellipsoid and contact theory goes back to
\textcite{John1948,DanzerLaugwitzLenz1957}; see also
\textcite[\S8.4.1]{BoydVandenberghe2004}.

The contact identity has the optimal-design normalization
\[
 \mu_i=\lambda_iF(p_i),\qquad
 \sum_i\mu_i=N,\qquad
 M=\frac{Q_*^{-1}}{N}
   =\sum_i\frac{\mu_i}{N}w(p_i)w(p_i)^T .
\]
Feasibility gives $w(p)^TM^{-1}w(p)\leq N$, with equality at the
contacts. This is the equivalence between determinant maximization
and maximum-variance minimization established by
\textcite[\S2]{KieferWolfowitz1960}, as noted by
\textcite[proof of Theorem~2.2]{IllmerNetzer2026}.
An earlier use of $\log\det$ to select an analytic-center Gram matrix,
under strict feasibility, appears in
\textcite[\S2.2.2, p.~273]{PeyrlParrilo2008}.
Their constraints impose an exact SOS representation of a fixed
polynomial; the nonnegative-remainder construction used here is the
one in \textcite[Theorem~2.2]{IllmerNetzer2026}.
\end{remark}

\section{Ten zeros of a ternary sextic}
\label{sec:sextic-zeros}

The finite-zero bound is classical:
\textcite[Theorem~3.7, p.~7]{CLR1980} prove that a nonnegative
ternary sextic with more than ten real projective zeros is SOS.
We record the geometric argument, including the ten-zero equality case.

\begin{lemma}\label{lem:sextic-ten}
A non-SOS form $g\in P_{3,6}$ is absolutely irreducible and has at
most ten real projective zeros. If it has ten, these are its only
complex singularities, all are solitary ordinary nodes, and $g$
spans an exposed extreme ray.
\end{lemma}

\begin{proof}
In a factorization of a nonnegative polynomial over $\R$, an
irreducible factor that changes sign must occur to an even power.
Every other factor can be oriented to be nonnegative. A nontrivial
factorization of a nonnegative ternary sextic would therefore express
it as a product of squares and nonnegative factors of degrees two or
four. Hilbert's theorem makes all these factors SOS, and a product
of sums of squares is a sum of squares. Thus a non-SOS sextic is
irreducible over $\R$. If it were reducible over $\C$, it would be
a scalar multiple of $a\overline a$ for a complex cubic $a$.
Nonnegativity makes the scalar positive, again giving two real
squares. Hence it is absolutely irreducible.

Every real zero is singular. The irreducible complex plane sextic
$X=V(g)$ has only finitely many singular points, and the genus formula
for its normalization $\nu:B\to X$ is
\begin{equation}\label{eq:genus}
10=p_a(X)=g(B)+\sum_{p\in X(\C)}\delta_p.
\end{equation}
Here the plane-curve genus and the normalization exact sequence give
the formula; see \textcite[Tags \texttt{0BYD} and \texttt{0C1R}]{StacksProject}.
Each real zero contributes at least one. This proves the bound ten.
If there are ten, each contributes exactly one, there are no other
singularities, and $g(B)=0$. A plane singularity with $\delta=1$ is
a node or a cusp. A real cusp, or a node with real branches, would
give real smooth points near it. Such points cannot occur on the
zero curve of a nonnegative form. Thus all ten singularities are
nodes with conjugate tangent directions. Their affine quadratic
parts are positive definite; these are the \emph{round} zeros.

For the final step we use the B\'ezout argument in
\textcite[Theorem~7.2]{Reznick2007}.
Let $h\in P_{3,6}$ vanish at all ten points. Both $g$ and $h$ have
multiplicity at least two at each point. If $g$ did not divide $h$,
B\'ezout would give total intersection multiplicity $36$, whereas
the ten points contribute at least $10\cdot2\cdot2=40$.
Thus $h$ is a nonnegative scalar multiple of $g$, and the ten
evaluations expose its ray.
\end{proof}

The exposed-ray characterization is also recorded in
\textcite[Remarks~4.16(1)--(2)]{KunertScheiderer2018}. In particular, a
non-SOS exposed ternary sextic has exactly ten zeros: by
Lemma~\ref{lem:exposed-ideal}, evaluation of the ten-dimensional
cubic space is injective, while Lemma~\ref{lem:sextic-ten} gives
the opposite bound.

\section{Ten zeros of a quaternary quartic}
\label{sec:quartic-zeros}

We use two classical inputs. Choi, Lam, and Reznick proved that a
nonnegative quaternary quartic with more than eleven real projective
zeros is SOS \cite[Main Theorem, p.~2]{CLR1980}.
The sharp threshold of ten is given in
\textcite[Proposition~7, p.~1725]{BHORS2012}, using Kharlamov's
bound of ten connected components for a real quartic surface in
$\PP^3$ \cite{Kharlamov1972}. We use the smooth-surface version
of that bound below. The next lemma explains why degeneracies
cause no gap in passing from independent contacts to exposure.

\begin{lemma}[The ten-zero face]\label{lem:quartic-ten}
Let $0\ne g\in P_{4,4}$ vanish at ten distinct real projective
points $Z=\{p_1,\ldots,p_{10}\}$, and assume $I_2(Z)=0$.
Then $Z(g)=Z$, all ten zeros are round, and $P_Z$ is an exposed ray.
\end{lemma}

\begin{proof}
Every nonzero $h\in P_Z$ is non-SOS: in an SOS expression, each
quadratic summand would belong to $I_2(Z)=0$. The finite-zero bound
therefore gives $Z(h)=Z$ for every such $h$.
After choosing nonzero representatives for the $p_i$, the evaluation
map from the ten-dimensional quadratic space to $\R^{10}$ is an
isomorphism. Choose interpolation quadratics $q_i$ satisfying
\begin{equation}\label{eq:interpolation}
 q_i(p_j)=\delta_{ij}.
\end{equation}

\smallskip\noindent
\emph{Roundness.}
Suppose the affine Hessian of $g$ at $p=p_i$ has a nonzero null
direction $v$. Work in an affine chart $L=1$, with $L(p)=1$ and
$L(v)=0$, and choose a linear form $\ell$ with $\ell(p)=0$ and
$\ell(v)=1$. The zero, critical-point, and Hessian-kernel conditions
eliminate the terms of degrees zero, one, and two in this restriction.
Nonnegativity also forces the cubic coefficient to vanish, so
\begin{equation}\label{eq:null-line}
 g(p+uv)=Cu^4,
 \qquad C>0.
\end{equation}
Here $C=0$ would put a whole real line in $Z(g)$.

Choose disjoint small projective neighborhoods $U_j$ of the ten
points with $g>0$ on their boundaries. Take $U_i$ to be an affine
ball in $L=1$, small enough that
$1/2\leq q_i^2\leq2$ on its closure. Let $M>0$ bound $\rho^2$
on that closure. For small $t>0$, set
\begin{equation}\label{eq:quartic-perturb}
 \delta_t=\frac{t^2}{16C},\qquad
 \eta_t=\frac{\delta_t}{4M},\qquad
 g_t=g-t(\ell L)^2+\delta_tq_i^2-\eta_t\rho^2.
\end{equation}
The polynomial $g_t$ is a homogeneous quartic, with no claim of
nonnegativity. It remains positive on all ten boundaries for small
$t$. At $p_j$, $j\ne i$, it is strictly negative, by
\eqref{eq:interpolation}. On the separating plane $\ell=0$
inside $U_i$, it satisfies
\[
 g_t\geq\delta_t/2-\eta_tM\geq\delta_t/4>0.
\]
At the two points $p\pm\sqrt{t/(2C)}\,v$, equation
\eqref{eq:null-line} gives
\[
 g_t\leq-\frac{t^2}{4C}+2\delta_t
       =-\frac{t^2}{8C}<0.
\]
These points lie on opposite sides of the separating plane.

Following paths from the negative points to the positive boundaries
produces a zero in each of the other nine neighborhoods and a zero
in each half of $U_i$. A connected component of the zero set cannot
leave one of these regions across its strictly positive boundary.
Thus $V(g_t)(\R)$ has at least eleven connected components. An
arbitrarily small generic perturbation preserves the compact strict
sign barriers and makes the complexification of the surface nonsingular.
This contradicts
Kharlamov's bound. All zeros of $g$ are therefore round. The same
argument applies to every nonzero member of $P_Z$.

\smallskip\noindent
\emph{The face is a ray.}
If a nonnegative form $k$ has finitely many round zeros and another
nonnegative form $h$ vanishes there, then $k\geq\varepsilon h$
for some $\varepsilon>0$. Near a zero, the lower quadratic bound
for $k$ and the vanishing of the value and gradient of $h$ give this
inequality. Away from the zeros it follows by compactness.

If $g,h\in P_Z\setminus\{0\}$ were linearly independent, let
\[
 t_* =\sup\{t\geq0:g-th\geq0\}.
\]
The preceding domination gives $t_*>0$, and integration bounds it
above. Closedness gives $k=g-t_*h\in P_Z\setminus\{0\}$.
It has exactly $Z$ as its zero set, with all zeros round. Domination
applied to $k,h$ gives $k\geq\varepsilon h$, contradicting maximality.
Thus $P_Z$ is a ray, exposed by the ten evaluations.
\end{proof}

For $(n,2d)=(4,4)$ or $(3,6)$, the space $H_{n,d}$ has dimension
ten. Proposition~\ref{prop:optimization} gives at least ten
projective zeros of the non-SOS remainder. The corresponding upper
bound gives exactly ten, a conclusion already obtained in
\textcite[Theorem~6.1]{IllmerNetzer2026}.
Lemmas~\ref{lem:sextic-ten} and
\ref{lem:quartic-ten} then prove part~\textup{(i)} of
Theorem~\ref{thm:positive}.

\section{Quadratic multipliers for the exposed remainders}
\label{sec:exposed-multipliers}

\subsection{Quaternary quartics: projection from a node}

Let $g$ span a non-SOS exposed extreme ray of $P_{4,4}$.
Lemma~\ref{lem:exposed-ideal} and the quartic zero bound give
$|Z(g)|=10$ and $I_2(Z(g))=0$.
Move a chosen zero to $(0:0:0:1)$. With $x=(x_1,x_2,x_3)$ and the last
variable denoted by $u$, write
\begin{equation}\label{eq:node-form}
 g(x,u)=a(x)u^2+2b(x)u+c(x),
 \qquad \deg(a,b,c)=(2,3,4).
\end{equation}
The zero is round by Lemma~\ref{lem:quartic-ten}, so $a$ is a
positive definite ternary quadratic. The branch-curve result in
\textcite[proof of Theorem~3, pp.~1727--1728]{BHORS2012} says that
\begin{equation}\label{eq:branch-factor}
 ac-b^2=K\overline K=r_1^2+r_2^2
\end{equation}
for a complex ternary cubic $K=r_1+ir_2$. A positive scalar, if
present, has been absorbed into $K$. Completing the square gives
\begin{equation}\label{eq:quartic-certificate}
 \boxed{\quad ag=(au+b)^2+r_1^2+r_2^2.\quad}
\end{equation}
As a quadratic in four variables, $a$ has rank three and kernel
the chosen node.

The determinantal statement in the cited work is a representation
by a \emph{complex} symmetric $4\times4$ pencil. Formula
\eqref{eq:quartic-certificate} uses its branch factorization
directly and requires no claim that this pencil can be chosen real.
The formula is valid at each chosen zero of an exposed extreme
quartic. It does not assert that the coefficient $a$ in
\eqref{eq:node-form} is a multiplier for an arbitrary boundary
quartic.

\subsection{Ternary sextics: the normalization conic}

\begin{proposition}\label{prop:conic-multiplier}
Let $g\in P_{3,6}\setminus\sos_{3,6}$ have ten distinct real
projective zeros. For every $p\in Z(g)$ there are real quartics
$h_1,h_2,h_3$ and a nonnegative quadratic $q$ of rank two, with
projective kernel $p$, such that $qg=h_1^2+h_2^2+h_3^2$.
\end{proposition}

\begin{proof}
Let $X=V(g)$ and let $\nu:B\to X$ be its normalization. By
Lemma~\ref{lem:sextic-ten}, $B$ has genus zero and the only
singularities are the ten solitary nodes. It has no real points:
the points over each node are conjugate, and a real point elsewhere
would map to a real smooth point of $X$. A smooth proper genus-zero
curve is a plane conic \cite[Tag \texttt{0C6N}]{StacksProject}.
Since $B(\R)$ is empty, diagonalizing its quadratic equation identifies
it over $\R$ with the anisotropic conic
\begin{equation}\label{eq:empty-conic}
 B:\quad u_1^2+u_2^2+u_3^2=0.
\end{equation}

Let $D$ be the reduced inverse image of the ten nodes, and put
$L=\nu^*\calO_X(1)$. Then $\deg D=20$ and $\deg L=6$.
For an ordinary node, the conductor ideal is its maximal ideal.
Indeed, over $\C$ the completed nodal ring is
$\C[[r,t]]/(rt)$ \cite[Tag \texttt{0C46}]{StacksProject}; in its normalization
$\C[[r]]\oplus\C[[t]]$, the conductor consists of pairs whose
two constant terms are zero. Consequently
\[
 \calI_{Z,X}=\nu_*\calO_B(-D).
\]
Restriction and the equation of the sextic give
\begin{equation}\label{eq:conductor-sequence}
 0\longrightarrow\calO_{\PP^2}(-2)
 \longrightarrow\calI_Z(4)
 \longrightarrow\nu_*\bigl(L^{\otimes4}(-D)\bigr)
 \longrightarrow0.
\end{equation}
Both $H^0(\PP^2,\calO(-2))$ and $H^1(\PP^2,\calO(-2))$
vanish \cite[Tag \texttt{01XT}]{StacksProject}, so
\begin{equation}\label{eq:adjoint-space}
 I_4(Z)\simeq H^0\bigl(B,L^{\otimes4}(-D)\bigr).
\end{equation}

Write $A=\calO_B(1)$ for the hyperplane bundle in
\eqref{eq:empty-conic}; it has geometric degree two. The bundle
$L^{\otimes4}(-D)$ has degree $24-20=4$, and hence is isomorphic
over $\R$ to $A^{\otimes2}$. To see the uniqueness by degree,
a degree-zero line bundle on $B$ becomes trivial on
$B_{\C}\simeq\PP^1_{\C}$ and its one-dimensional space of
sections descends to a nowhere-zero real section. Thus a
degree-zero bundle is trivial; see also
\textcite[Tag \texttt{0C6M}]{StacksProject}. In particular, the real divisor
$\nu^{-1}(p)$ of degree two is the divisor of a real section
$s\in H^0(B,A)$.

Choose this $s$ and a real isomorphism
$A^{\otimes2}\simeq L^{\otimes4}(-D)$. Through
\eqref{eq:adjoint-space}, lift the three sections
$su_1,su_2,su_3$ uniquely to real quartics $h_1,h_2,h_3$.
The same bundle isomorphism and the same inclusion into $L^{\otimes4}$
are used for all three lifts. Their squared sum therefore restricts
to zero on $X$, because $s^2(u_1^2+u_2^2+u_3^2)=0$ on $B$.
Absolute irreducibility gives
\begin{equation}\label{eq:sextic-certificate}
 h_1^2+h_2^2+h_3^2=qg
\end{equation}
for a real quadratic $q$. The numerator is not the zero polynomial.
Since $g>0$ on a dense real set, the identity implies $q\geq0$.

At the chosen node $p$, the conductor contributes one order of
vanishing on each branch, and $s$ contributes another. Therefore
each $h_i$ belongs to the square of the nodal maximal ideal.
The ambient equation $g$ itself has order two, so the ambient
quartic $h_i$ also vanishes to order at least two at $p$.
The numerator in \eqref{eq:sextic-certificate} has order at least
four there, whereas $g$ has order two. Thus $q(p)=0$.
Its rank is at most two, and Lemma~\ref{lem:rank-one} excludes
rank one. This proves the proposition.
\end{proof}

The degree convention in this proof matters: $\calO_B(1)$ has
degree two, whereas its complex pullback to $\PP^1$ is
$\calO_{\PP^1}(2)$. The construction uses elementary facts about
normalization, plane curves, and line-bundle cohomology; standard
background can be found in \textcite{Hartshorne1977}.

\section{Adding the SOS part and reaching the boundary}
\label{sec:extension}

For $F>0$ outside the SOS cone, use $F=g+s$ from
Theorem~\ref{thm:positive}\textup{(i)} and the multiplier just
constructed for $g$. Since the product of two sums of squares is
SOS,
\begin{equation}\label{eq:add-sos}
 qF=qg+qs\in\sos_{n,2d+2}.
\end{equation}
This preserves the rank of $q$: it is three for the quartic
construction and two for the sextic construction.

Now let $F\geq0$. The approximants
\[
 F_\varepsilon=F+\varepsilon\rho^d,\qquad\varepsilon>0,
\]
are strictly positive. If $F$ is non-SOS, closedness of the SOS
cone ensures that $F_\varepsilon$ remains non-SOS for sufficiently
small $\varepsilon$. Normalize the corresponding quadratic
matrices by $\tr A_\varepsilon=1$. A convergent subsequence gives
a nonzero multiplier of rank at most $n-1$, by
Lemma~\ref{lem:sos-closed}. For non-SOS $F$, rank one is excluded
by Lemma~\ref{lem:rank-one}. If $F$ is SOS, any nonzero square of
a linear form is a quadratic multiplier. This proves
Theorem~\ref{thm:positive}.

The argument requires neither persistence of particular zeros under
limits nor closedness of the set of extreme rays. It extends the
\emph{multiplier identity} to the boundary, and makes no claim that
an exposed-remainder decomposition of the form
\eqref{eq:decomposition} persists on every boundary face.
Passing to limits after normalizing the coefficients of a rational
SOS representation already appears in
\textcite[\S8, pp.~193--194]{Hilbert1893}; trace one provides the
compact normalization used here for quadratic SOS multipliers.

\section{The prescribed leading multiplier: conjecture and counterexamples}
\label{sec:prescribed}

Choose a real zero $p$ of a nonnegative quaternary quartic $F$ and
move it to $(0:0:0:1)$. Nonnegativity removes the $u^4$ and $u^3$
terms, giving
\[
 F(x,u)=a(x)u^2+2b(x)u+c(x),\qquad
 \deg(a,b,c)=(2,3,4),\qquad a,c,\Delta:=ac-b^2\geq0.
\]
The prescribed-leading-multiplier conjecture of
\textcite[p.~2, after Theorem~4]{Pasechnik2026} asserted that
\begin{equation}\label{eq:prescribed-conjecture}
                         aF\in\sos_{4,6}
\end{equation}
always holds. When discussing $a$ as a multiplier we assume $a\ne0$;
if $a=0$, then $b=0$ and $F=c$ is already SOS.
This conjecture concerns the specific coefficient $a$ attached to
the chosen zero. The existence of some quadratic multiplier, proved
above, is a weaker assertion.

\subsection{Every extreme quartic and every chosen zero}

The exposed case follows from \eqref{eq:quartic-certificate}.
Recall Straszewicz's theorem \cite{Straszewicz1935}, in the form
\cite[Theorem~18.6, pp.~167--168]{Rockafellar1970}: for a
finite-dimensional compact convex set $C$,
\[
 \operatorname{Exp}(C)\subseteq\operatorname{Ext}(C)
       \subseteq\overline{\operatorname{Exp}(C)},
\]
where $\operatorname{Exp}(C)$ denotes points that are unique
minimizers of a linear functional, and $\operatorname{Ext}(C)$
denotes extreme points. Density is relative to the set of extreme
points. For example, a triangle has exactly three exposed points,
its vertices. The theorem neither makes the whole boundary a limit
of exposed points nor says that a limit of exposed points must be
extreme.

For forms, use the compact base
$C=\{G\in P_{n,2d}:L(G)=1\}$, with $L$ as in
Section~\ref{sec:preliminaries}. Compactness follows because $L$ is
strictly positive on every nonzero nonnegative form: an unbounded
sequence in $C$, normalized by its coefficient norm, would have a
nonzero nonnegative limit on which $L$ vanishes. Extreme points of
$C$ correspond to extreme rays of $P_{n,2d}$. If $\ell$ has the
unique minimizer $G$ on $C$ and $m=\min_C\ell$, then
$\ell-mL\in P_{n,2d}^*$ exposes the ray of $G$; the converse is
immediate. Thus every normalized extreme form is a coefficient
limit of normalized exposed extreme forms.

This theorem alone gives no persistence of a specified zero.
To prove the prescribed-multiplier statement, we need to control
both the form and a supporting functional. The next lemma gives
this stronger approximation; its special case $\ell_0=0$ also
proves the compact form of Straszewicz's theorem.

\begin{lemma}[Approximation with a prescribed supporting functional]
\label{lem:normal-approximation}
Let $C$ be a compact convex set in a finite-dimensional real vector
space, let $x$ be an extreme point, and suppose that $\ell_0$ is a
linear functional minimized at $x$. There are exposed points
$x_j\to x$ and linear functionals $\ell_j\to\ell_0$ whose unique
minimizers on $C$ are $x_j$.
\end{lemma}

\begin{proof}
For an open neighborhood $U$ of $x$, extremality gives
$x\notin\operatorname{conv}(C\setminus U)$. The latter set is
compact. Strict separation gives a linear $h$ with
$h(x)<\min_{C\setminus U}h$. Thus $\ell_0+\varepsilon h$ has all
its minimizers in $U$ for every $\varepsilon>0$, with a strict
gap outside $U$. A sufficiently small perturbation preserves this
gap.

Functionals with a unique minimizer are dense; this also follows
from \textcite[Corollary~25.1.3 and Theorem~25.5]{Rockafellar1970}.
Here is an elementary verification. After choosing an inner product,
identify a functional $v$ with its vector. Choose $z_R\in C$
maximizing $\|z-Rv\|^2$, and put $v_R=v-z_R/R$. Maximality gives
\[
 v_R\cdot(y-z_R)\geq\frac{\|y-z_R\|^2}{2R}\qquad(y\in C).
\]
Hence $v_R$ has the unique minimizer $z_R$, and $v_R\to v$.
Apply this perturbation after choosing $\varepsilon\|h\|$
arbitrarily small, and then let $U$ shrink to $x$.
If $C\setminus U$ is empty, only the density step is needed.
\end{proof}

\begin{proposition}[The natural multiplier on every extreme ray]
\label{prop:extreme-prescribed}
Let $F\in P_{4,4}\setminus\sos_{4,4}$ span an extreme ray, and
let $p$ be any real projective zero. In coordinates adapted to $p$,
write $F=au^2+2bu+c$. Then $a$ has rank two or three, and
\[
                         aF=h_1^2+h_2^2+h_3^2
\]
for real cubics $h_i$, allowing zero summands.
\end{proposition}

\begin{proof}
Normalize $L(F)=1$; this positive rescaling does not affect the
assertion. Use the compact base
$C=\{G\in P_{4,4}:L(G)=1\}$. Choose a unit representative of $p$.
Lemma~\ref{lem:normal-approximation}, with $\ell_0=\ev_p$, gives
exposed $F_j\to F$ and exposing functionals $\ell_j\to\ev_p$.
Put $m_j=\min_C\ell_j$ and $\varphi_j=\ell_j-m_jL$. Then
$\varphi_j\in P_{4,4}^*$ exposes the ray of $F_j$, and
$\varphi_j\to\ev_p$, since $m_j\to0$.

Use the evaluation description of the dual cone to write
\[
 \varphi_j=\sum_r\lambda_{jr}\ev_{z_{jr}},
 \qquad \lambda_{jr}>0,\quad z_{jr}\in S^3.
\]
The equality $\varphi_j(F_j)=0$ forces every $z_{jr}$ to be a
zero of $F_j$. For $\rho(X)=\|X\|^2$, set
$H_p(X)=\rho(X)(\rho(X)-(p\cdot X)^2)$. Then
\[
 \sum_r\lambda_{jr}=\varphi_j(\rho^2)\longrightarrow1,\qquad
 \sum_r\lambda_{jr}\bigl(1-(p\cdot z_{jr})^2\bigr)
       =\varphi_j(H_p)\longrightarrow0.
\]
At least one support point $p_j$ therefore satisfies
$1-(p\cdot p_j)^2\to0$. Choosing signs gives $p_j\to p$.

In the chosen coordinates $p=e_4$. Take orthogonal maps $T_j\to I$
with $T_jp=p_j$. The forms $G_j=F_j\circ T_j$ are exposed,
converge to $F$, and vanish at $p$. They are non-SOS for all
sufficiently large $j$, by closedness of the SOS cone. Write
$G_j=a_ju^2+2b_ju+c_j$, so $a_j\to a$.
The exposed construction gives $a_jG_j=\sum_{i=1}^3h_{ji}^2$.
The sums of the squared spherical $L^2$ norms of these three
cubics equal $L(a_jG_j)$ and are bounded. A subsequence of
their coefficient vectors converges, giving
$aF=\sum_{i=1}^3h_i^2$.

If $a=0$, nonnegativity forces $b=0$, and Hilbert's ternary-quartic
theorem makes $F=c$ SOS. Rank one is excluded by
Lemma~\ref{lem:rank-one}. Thus $\rank a\in\{2,3\}$.
\end{proof}

The proof selects approximants and zeros converging to the
\emph{prescribed} zero. It does not require the approximating forms
eventually to vanish at that zero in the original coordinates.

\subsection{Elementary sufficient conditions}

If $F$ is SOS, then $aF$ is SOS. More generally,
\[
                    aF=(au+b)^2+\Delta
\]
shows that $\Delta\in\sos_{3,6}$ is sufficient.
It is not necessary: \textcite[\S4]{Pasechnik2026} gives examples
with $aF$ SOS and $\Delta$ non-SOS. Thus non-SOS of the
discriminant alone does not refute \eqref{eq:prescribed-conjecture}.

Rank one is also automatic. After scaling write $a=\ell^2$;
nonnegativity forces $b=\ell r$, and
$F=(\ell u+r)^2+c-r^2$, with $c-r^2\geq0$ a ternary quartic.
Likewise, if $b=a\ell$, then
$F=a(u+\ell)^2+c-a\ell^2$ is SOS.
These elementary cases are discussed in
\textcite[\S3.1]{Pasechnik2026}.

\subsection{Coleman's counterexample with positive definite \texorpdfstring{$a$}{a}}

The first counterexample to the general conjecture was found by
Coleman. We use the following family from his unpublished manuscript
\cite[\S6, equations~(18)--(19) and Theorem~6.2, pp.~20--21]{Coleman2026}.
Put $s=y^2+z^2$, $D=y^2-z^2$, and, for $A\geq0$, define
\begin{equation}\label{eq:coleman-family}
 \begin{gathered}
 a_A=Ax^2+s,\qquad b_A=(A+1)xD,\\
 c_A=x^4-x^2s+(A+1)D^2+y^2z^2,\qquad
 F_A=a_Au^2+2b_Au+c_A.
 \end{gathered}
\end{equation}
The identity
\begin{equation}\label{eq:coleman-positive}
 \begin{split}
 sF_A={}&A\bigl[y(ux+D)\bigr]^2+A\bigl[z(ux+D)\bigr]^2
       +(su+xD)^2\\
       &+\bigl[y(x^2-y^2)\bigr]^2+\bigl[z(x^2-z^2)\bigr]^2
 \end{split}
\end{equation}
proves $F_A\geq0$ on $s>0$ and then everywhere by continuity.
It vanishes at $(0:0:0:1)$, so it is a boundary form.
At $A=9$, however,
\begin{equation}\label{eq:coleman-failure}
                  (9x^2+y^2+z^2)F_9\notin\sos_{4,6}.
\end{equation}

For clarity, the needed obstruction is stronger than non-SOS of
$\Delta_A=a_Ac_A-b_A^2$. Coleman proves that
$a_A^2\Delta_A$ is SOS of quintics in the ideal $(a_A,b_A)$
if and only if $0\leq A\leq8$. If $a_AF_A$ were SOS, its
cubic factors would have $u$-degree at most one:
\[
 a_AF_A=\sum_i(uP_i+Q_i)^2.
\]
Substituting $u=-b_A/a_A$ and clearing denominators would give
\[
               a_A^2\Delta_A=\sum_i(a_AQ_i-b_AP_i)^2,
\]
an excluded ideal SOS at $A=9$. This proves
\eqref{eq:coleman-failure}. In particular, $F_9$ is non-SOS.

The invertible substitution $x=X/3$ puts this example in the
fixed-leading-coefficient cone $a=X^2+y^2+z^2$:
\begin{equation}\label{eq:coleman-normalized}
 \begin{gathered}
 \widetilde a=X^2+y^2+z^2,\qquad
 \widetilde b=\tfrac{10}{3}X(y^2-z^2),\\
 \widetilde c=\tfrac{X^4}{81}
       -\tfrac{X^2(y^2+z^2)}9
       +10(y^2-z^2)^2+y^2z^2,\\
 \widetilde F=\widetilde a u^2+2\widetilde b u+\widetilde c.
 \end{gathered}
\end{equation}
Then $\widetilde F\geq0$ but
$\widetilde a\widetilde F\notin\sos_{4,6}$. Its alternative
multiplier $y^2+z^2$ still works.
Also, $F_A=F_0+A(ux+D)^2$ with $F_0\geq0$, so $F_9$ is
not extreme. There is no conflict with
Proposition~\ref{prop:extreme-prescribed}.

\subsection{Why adding an SOS can change the answer}

If $F=g+s_1$ with $s_1$ SOS, a successful multiplier $q$ for $g$
continues to work for $F$, by $qF=qg+qs_1$.
If both forms vanish at a chosen zero and
$s_1=\sum_i(u\ell_i+r_i)^2$, their leading coefficients satisfy
$a_F=a_g+\sum_i\ell_i^2$. The coefficient $a_g$ can therefore
remain a multiplier even when the new coefficient $a_F$ fails.

Coleman's rank-two example makes this explicit
\cite[Theorem~5.1, pp.~17--18]{Coleman2026}. Let
\[
 C=w^4+u^2y^2+u^2z^2+y^2z^2-4uyzw,\qquad
 F_\theta=C+\theta(uz-yw)^2,\quad\theta>0.
\]
The multiplier $q_0=y^2+z^2$ works for $C$, as in
Section~\ref{sec:examples}, and hence for $F_\theta$.
Its natural leading coefficient is instead
$a_\theta=y^2+(1+\theta)z^2$, and
$a_\theta F_\theta$ is not SOS. Thus rank two of $a$ alone
does not suffice either. Coleman also gives a counterexample
with a unique real zero and positive definite transverse leading
quadratic \cite[Theorem~5.2]{Coleman2026}.

\section{The multiplier feasibility SDP}
\label{sec:sdp}

For a fixed input $F\in H_{n,2d}$, let $z_{d+1}$ be the vector of
all degree-$(d+1)$ monomials. The trace-normalized two-Gram-matrix
formulation below is the homogeneous quadratic-denominator case of
\textcite[\S2.1, equation~(3) and Proposition~2.1]{GKZ2012}.
The existence of a nonzero quadratic
SOS multiplier is exactly the feasibility of
\begin{equation}\label{eq:sdp}
 \begin{aligned}
  &A\succeq0,\qquad G\succeq0,\qquad\tr A=1,\\
  &(x^TAx)F(x)=z_{d+1}(x)^TGz_{d+1}(x).
 \end{aligned}
\end{equation}
The identity is imposed coefficient by coefficient. Since $F$ is
fixed, all these equations are linear in the entries of $A,G$.
The trace condition removes the zero multiplier. Thus
\eqref{eq:sdp} is a finite SDP, and Theorem~\ref{thm:positive}
proves its feasibility throughout the two cones in the title.

\begin{center}
\begin{tabular}{@{}lccc@{}}
\toprule
Input cone & Multiplier matrix & Numerator Gram matrix & Coefficient equations\\
\midrule
$P_{4,4}$ & $4\times4$ & $20\times20$ & $84$\\
$P_{3,6}$ & $3\times3$ & $15\times15$ & $45$\\
\bottomrule
\end{tabular}
\end{center}

The equation $\tr A=1$ is additional to the coefficient equations
in the table. Rank constraints are unnecessary for feasibility.
The theorem guarantees a low-rank feasible multiplier, but imposing
its rank directly would introduce a nonconvex constraint.

\section{Obstructions in the next parameter pairs}
\label{sec:obstructions}

The word ``only'' in Theorem~\ref{thm:classification} needs
obstructions in all three minimal larger pairs. A result for
$P_{4,6}$ alone would not settle $P_{5,4}$ or $P_{3,8}$.

\subsection{Ternary octics}

\textcite[Example~4.18]{BSV2019} prove that every nonnegative
ternary octic has a quartic SOS multiplier.
Their converse in \cite[Theorem~1.2]{BSV2019}, applied to
$X=\PP^2$, $j=4$, and $k=1$, gives nonnegative ternary octics
with no nonzero quadratic SOS multiplier; the octic statement is
also explicit in their introduction, p.~62. Here $\PP^2\subset\PP^2$
is a totally real surface of minimal degree $1=1+\operatorname{codim}(\PP^2)$.
We use this established obstruction for $P_{3,8}$.
By Lemma~\ref{lem:sos-closed}, adding a sufficiently small
positive multiple of $\rho^4$ gives a strictly positive example
with the same obstruction.

\subsection{A quaternary sextic with least multiplier degree four}
\label{subsec:R4}

Put $a_i=x_i^2$ for $i=1,\ldots,4$, $s=\sum_i a_i$,
$p_4=\sum_i a_i^2$, $e_2=\sum_{i<j}a_ia_j$, and
$P=x_1x_2x_3x_4$. The generalized Robinson sextic is
\begin{equation}\label{eq:R4}
 R_4=s^3-5sp_4+6\sum_i a_i^3.
\end{equation}
This is twice the normalization used for the generalized Robinson
form in \textcite{CLR1987}, and exactly the polynomial $f_{4,2}$ of
\textcite[Example~5.3, item~1, p.~201]{GKZ2012}. They establish
$f_{4,2}\notin\mathrm{SOS}/\mathrm{SOS}_{\deg\leq2}$: no nonzero
quadratic SOS polynomial $q$ satisfies $qR_4\in\sos_{4,8}$.
This obstruction allows an arbitrary quadratic multiplier, depending
on the form. For completeness, we give a direct zero-set proof below,
together with an explicit degree-four certificate. Define quintics
\[
 B_i=x_i(3a_i^2-2sa_i+e_2),\qquad
 C_i=x_i(3a_i^2-2p_4+e_2).
\]
The exact identity
\begin{equation}\label{eq:R4-certificate}
 4s^2R_4=3\sum_{i=1}^4 C_i^2
          +5\sum_{i=1}^4 B_i^2
          +120\sum_{i=1}^4(x_iP)^2
\end{equation}
proves nonnegativity and gives a quartic SOS multiplier.

Consider the 28 projective points consisting of the signed
permutations of $(1,1,0,0)$ and $(1,1,1,0)$. Substitution shows
that all belong to $Z(R_4)$. Write this set as $Z$. Its quartic
vanishing space is
\begin{equation}\label{eq:R4-I4}
 I_4(Z)=\Span\{x_ix_j(x_i^2-x_j^2):i<j\}
         \oplus\R P.
\end{equation}
Here is a direct check. Decompose a quartic under independent
changes of sign of the variables. For an even part
$\sum_i A_i x_i^4+\sum_{i<j} B_{ij}x_i^2x_j^2$, support-two
zeros give $B_{ij}=-A_i-A_j$, and support-three zeros give
$A_i+A_j+A_k=0$ for every triple. Thus the even part is zero.
For a part with precisely $i,j$ odd, write it as
$x_ix_j\sum_k c_kx_k^2$. The same zeros give $c_i+c_j=0$
and $c_k=0$ for $k\notin\{i,j\}$. The all-odd part is a
multiple of $P$. This proves \eqref{eq:R4-I4}.

Every member of this space vanishes at the four coordinate points
$e_i$, where $R_4(e_i)=2$. If $qR_4=\sum_j h_j^2$ with
$q\geq0$ quadratic, then each quartic $h_j$ belongs to $I_4(Z)$.
Evaluation at $e_i$ forces $q(e_i)=0$ for all four $i$. A positive
semidefinite quadratic matrix with zero diagonal is zero. Hence
$q=0$. Together with \eqref{eq:R4-certificate}, this shows that
the least SOS multiplier degree for $R_4$ is exactly four.

\subsection{Quinary quartics}
\label{subsec:P54}

We give a construction proving that quadratic SOS multipliers do
not suffice for $P_{5,4}$. The construction uses the singular-point
multiplier obstruction of \textcite[Lemma~5.1]{BSV2019} and adapts
the positivity-lifting argument of
\textcite[proof of Proposition~5.15, pp.~83--84]{BSV2019} to three quadratic defining
equations. The coefficients defining the curve
are explicit; the final positive perturbation parameters are
existential.

\begin{proposition}\label{prop:P54}
There are strictly positive quinary quartics with rational
coefficients that have no nonzero quadratic SOS multiplier.
\end{proposition}

\begin{proof}
Use coordinates $x_0,\ldots,x_4$ in this proof, with subscripts
on $x$ read modulo five. On $\PP^1$, set
\begin{equation}\label{eq:P54-param}
 Q_j(s,t)=(s+jt)^2+t^2,\qquad
 D=\prod_{j=0}^4 Q_j,\qquad
 \phi_j=D/Q_j\quad(0\leq j\leq4).
\end{equation}
The integer $j$ here is an index, not the imaginary unit. The five
quadratics have disjoint pairs of nonreal conjugate roots.
The degree-eight forms $\phi_j$ have no common zero. Their map
$\phi:\PP^1\to\PP^4$ is birational onto its image $C$:
off the roots of $D$, reciprocal coordinate ratios recover
$(Q_0:\cdots:Q_4)$, and these quadratics span the full space of
binary quadratics. The latter map is a linearly embedded Veronese
conic. The image has degree eight. Each root pair of $Q_j$ maps
to the coordinate point $e_j$; there are no other identifications.

Direct substitution shows that the following quadrics vanish on $C$:
\begin{align}
 A={}&5x_0x_1-32x_0x_2+39x_0x_3
           +15x_1x_2-32x_1x_3+5x_2x_3,\nonumber\\
 B={}&5x_0x_1-24x_0x_2+40x_0x_4
           +10x_1x_2-39x_1x_4+8x_2x_4,\label{eq:P54-quadrics}\\
 E={}&5x_0x_1-117x_0x_3+160x_0x_4
           +64x_1x_3-117x_1x_4+5x_3x_4.\nonumber
\end{align}
We verify that $C=V(A,B,E)$, including the absence of additional
components. Put $U=A+E$ and $V=B+E$. A determinant calculation gives
\begin{equation}\label{eq:P54-pencil}
 \det\bigl(\operatorname{Hess}(U+zV)\bigr)=-144\,p(z),
\end{equation}
where
\begin{align*}
 p(z)={}&125028z^5+764196z^4+1872329z^3\\
       &+2246056z^2+1312656z+299520.
\end{align*}
This polynomial has degree five and is squarefree. For example,
reducing modulo seven gives
\[
 p(z)\equiv(z^2-2z-2)(z^3+z^2+z-2)\pmod7,
\]
with coprime factors and no repeated root.

The five distinct projective roots of the pencil determinant imply
that $V(U,V)$ is smooth. Indeed, a singular point of the intersection
would be a kernel vector $x$ of a pencil matrix and would satisfy
$x^T\operatorname{Hess}(V)x=0$. The adjugate formula for the
derivative of the determinant would then make that pencil root
multiple. The same argument applies at infinity. This smooth
intersection is an irreducible surface: any two surface components
in $\PP^4$ would meet, contrary to smoothness. The independent
quadric $E$ cuts it properly, so $V(A,B,E)$ is a complete
intersection of three quadrics, of degree eight. Since it contains
the irreducible degree-eight curve $C$, it equals $C$; the complete
intersection is Cohen--Macaulay and has no embedded components
\cite[Tags \texttt{00SB} and \texttt{0BUS}]{StacksProject}, and the degree comparison
also gives multiplicity one.

For real $[s:t]$, every $\phi_j(s,t)$ is positive. Also, any real
point of $C$ other than the $e_j$ has a unique preimage, hence a
real preimage. Consequently the quartic
\begin{equation}\label{eq:P54-h}
 h(x)=\sum_{j=0}^4 x_j^3x_{j+1}
\end{equation}
is positive on the real parametrized component and vanishes at all
five $e_j$. At a root of $Q_j$, its pullback has a simple zero:
the term $\phi_j^3\phi_{j+1}$ has order one, while every other
term has order at least three.

Suppose, in the homogeneous coordinate ring of $C$, that
\begin{equation}\label{eq:P54-curve-certificate}
 qh=\sum_k r_k^2,
 \qquad q\in\sos_{5,2},\quad r_k\in\R[C]_3.
\end{equation}
At $e_j$, every $r_k$ vanishes. Pulling back to either root of
$Q_j$, the right-hand side has order at least two. If $q(e_j)$
were positive, the left-hand side would have order one. Thus
$q(e_j)=0$ for every $j$, forcing the positive semidefinite
quadratic $q$ to be zero.

We need this obstruction after making $h$ strictly positive on $C$.
The set of quartic classes admitting an identity of the form
\eqref{eq:P54-curve-certificate} with $0\ne q\succeq0$ is
closed. Here are the needed details. Normalize the ambient matrix
of $q$ to trace one. A nonzero positive semidefinite quadratic cannot
vanish identically on $C$, since $C$ contains the five coordinate
points. Thus a trace-one limit also represents a nonzero quadratic
class. On the finite-dimensional space $\R[C]_3$,
integration of products over the real parametrized component,
using unit representatives, is positive definite: that component
is Zariski dense in the irreducible curve. Choose an orthonormal
basis for this inner product. For a convergent sequence of quartic
classes, the trace of any positive semidefinite numerator Gram
matrix equals the integral of $q$ times the quartic and is bounded.
Both the multiplier matrices and these Gram matrices therefore
have convergent subsequences. This proves closedness exactly as in
Lemma~\ref{lem:sos-closed}.

Write $\rho=\sum_{j=0}^4x_j^2$. Since $h$ lies outside that
closed set, for every sufficiently small $\varepsilon>0$ the
class of $h+\varepsilon\rho^2$ still has no quadratic multiplier
on $C$. It is strictly positive on $C(\R)$. Since
$A^2+B^2+E^2$ vanishes precisely on $C(\R)$, compactness of
the unit sphere shows that
\begin{equation}\label{eq:P54-family}
 F_{\varepsilon,M}
   =h+\varepsilon\rho^2+M(A^2+B^2+E^2)
\end{equation}
is strictly positive on $\R^5\setminus\{0\}$ for all
sufficiently large $M$. A quadratic SOS certificate for
$F_{\varepsilon,M}$ would restrict to the excluded certificate
on $C$. Thus none exists. We may choose both $\varepsilon$ and
$M$ rational, proving the assertion.
For the same positivity-lifting mechanism with a finite common
zero set, compare \cite[proof of Theorem~3.1]{Blekherman2012}.
\end{proof}

\begin{remark}[What this establishes for $P_{5,4}$]
\label{rem:P54-upper}
Proposition~\ref{prop:P54} proves that a quadratic multiplier is
insufficient in general. Since SOS multipliers have even degree,
some quinary quartics require multiplier degree at least four.
The proposition does \emph{not} prove that degree four suffices
for every quinary quartic, or even give a degree-four certificate
for the entire family \eqref{eq:P54-family}. No such universal
upper bound is used in this paper.
\end{remark}

\subsection{Propagation and the classification}

\begin{lemma}\label{lem:propagation}
Failure to admit a nonzero quadratic SOS multiplier persists when
unused variables are added, and when a form is multiplied by an
even power of a nonzero real linear form.
\end{lemma}

\begin{proof}
Let $F(x)$ be a counterexample and suppose
$q(x,y)F(x)=\sum_j h_j(x,y)^2$ after adding variables $y$.
Set $y=0$. If $q(x,0)\ne0$, this gives an excluded multiplier
for $F$. If $q(x,0)=0$, positive semidefiniteness of $q$ kills
the mixed block, so $q$ depends only on $y$. Choose $b$ with
$q(b)=c>0$ and set $y=tb$. Then
\[
 ct^2F(x)=\sum_j h_j(x,tb)^2.
\]
Each polynomial $h_j(x,tb)$ vanishes at $t=0$, hence is divisible
by $t$. Divide by $t^2$
and set $t=0$ to obtain an SOS expression for $cF$, a
contradiction.

If $q\ell^{2k}F=\sum_j h_j^2$, every $h_j$ is divisible by
$\ell$, as in Lemma~\ref{lem:rank-one}. Repeating this
argument $k$ times and cancelling gives an excluded certificate
for $qF$.
\end{proof}

\begin{proof}[Proof of Theorem~\ref{thm:classification}]
Hilbert's theorem gives the SOS cases. In the two additional cases,
Theorem~\ref{thm:positive} supplies a quadratic multiplier.
Since non-SOS forms exist in both cones, a constant nonzero SOS
multiplier cannot suffice uniformly; degree two is optimal.

Every pair outside \eqref{eq:classification} dominates at least
one of $(3,8)$, $(4,6)$, $(5,4)$ under increasing the number of
variables and the even degree. The preceding obstructions and
Lemma~\ref{lem:propagation} therefore disprove universal quadratic
sufficiency in all those pairs. Each counterexample can be made
strictly positive by adding a sufficiently small positive multiple
of $\rho^d$, using Lemma~\ref{lem:sos-closed}.
This also proves equivalence of the assertions for all nonnegative
forms and for strictly positive forms. Alternatively, that
equivalence follows directly by trace-normalized compactness.
\end{proof}

\section{Two elementary certificates and proof dependencies}
\label{sec:examples}

For a concrete quartic example, let
\[
 G=(y^2+z^2)u^2-4xyzu+x^4+y^2z^2.
\]
This is the Choi--Lam quartic after permuting variables
\cite[Proposition~2.1, p.~3]{ChoiLam1977}.
The identity
\begin{align*}
 (y^2+z^2)G={}&\bigl((y^2+z^2)u-2xyz\bigr)^2\\
 &+\bigl(z(y^2-x^2)\bigr)^2
   +\bigl(y(x^2-z^2)\bigr)^2
\end{align*}
illustrates the completed-square mechanism. The associated
multiplier has rank two, so an ordinary round node is not needed
for this particular identity.

For the Robinson ternary sextic \cite{Robinson1973}
(see also \cite[\S5.4]{KunertScheiderer2018})
\[
 R=x^6+y^6+z^6-\sum_{\mathrm{sym}}x^4y^2+3x^2y^2z^2,
\]
where the symmetric sum contains six terms, one has
\begin{align*}
 (y^2+z^2)R={}&\bigl((y^2-z^2)(y^2+z^2-x^2)\bigr)^2\\
 &+\bigl(xy(x^2-y^2)\bigr)^2
   +\bigl(xz(z^2-x^2)\bigr)^2.
\end{align*}
This certificate is due to Robinson \cite[p.~273]{Robinson1973};
it is also the $t=1$ specialization of
\cite[equation~(5.11)]{Reznick2007}, divided by nine and with
the variables permuted.
These examples are illustrations; the preceding proofs do not
infer generality from them.

The logical dependencies of the positive theorem are:
\[
 \begin{gathered}
 \text{determinant maximization}\quad\Longrightarrow\quad I_d(Z(g))=0,\\
 \text{zero bounds and the ten-zero lemmas}
       \quad\Longrightarrow\quad g\text{ exposed extreme},\\
 \text{branch factorization or the normalization conic}
       \quad\Longrightarrow\quad qg\text{ is SOS},\\
 qF=qg+qs,\quad\tr A_q=1
       \quad\Longrightarrow\quad\text{the result for every }F\geq0.
 \end{gathered}
\]
The negative theorem additionally uses the published ternary-octic
obstruction, the quaternary-sextic obstruction of
\textcite[Example~5.3, item~1]{GKZ2012}, and
Proposition~\ref{prop:P54}. The accompanying exact-arithmetic
script checks the displayed polynomial identities, the quinary
parametrization and pencil determinant, and its squarefreeness.
No numerical SOS feasibility result is used as a proof.

\printbibliography
\end{document}